\documentclass[11pt]{amsart}

\usepackage[margin=1.3in]{geometry}
\usepackage{amsmath,amssymb,mathtools}
\usepackage[colorlinks,citecolor=blue,linkcolor=blue,urlcolor=blue]{hyperref}
\hypersetup{pdftitle={The Baire half of the 2n+1 problem},
  pdfauthor={Jos\'e de Jes\'us Pelayo-G\'omez}}

\newcommand{\N}{\mathbb N}
\newcommand{\Z}{\mathbb Z}
\newcommand{\one}{\mathbf 1}
\newcommand{\Sol}{\mathcal S}
\newcommand{\suc}{\mathrm{succ}}
\newcommand{\chiBM}{\chi_{\mathrm{BM}}}

\newcommand{\chiM}{\chi_{\mathrm M}}

\newtheorem{theorem}{Theorem}[section]
\newtheorem{proposition}[theorem]{Proposition}
\newtheorem{lemma}[theorem]{Lemma}
\newtheorem{corollary}[theorem]{Corollary}
\theoremstyle{definition}
\newtheorem{definition}[theorem]{Definition}
\newtheorem{problem}[theorem]{Problem}
\theoremstyle{remark}
\newtheorem{remark}[theorem]{Remark}

\numberwithin{equation}{section}
\title{The Baire half of the $2n+1$ problem}

\author{Jos\'e de Jes\'us Pelayo-G\'omez}
\address{Independent researcher}
\email{pelayuss@gmail.com}
\thanks{ORCID: \href{https://orcid.org/0009-0007-2619-6872}%
{\texttt{0009-0007-2619-6872}}.}

\date{15 December 2026}


\begin{document}

\begin{abstract}
Let \(F_1,\dots,F_n\) be Borel functions from a Polish space \(X\) to
itself. We prove that the graph generated by these functions has a
proper colouring with \(2n+1\) colours whose colour classes have the
Baire property. This answers the Baire measurable half of Problem~5.14
of Kechris and Marks; the measure half was answered in earlier work of
the author, and the constant \(2n+1\) is optimal. More generally, every
Borel graph with a Borel orientation of out-degree at most \(n\) admits,
for every Borel correspondence with \(2n+1\) colours and every
compatible Polish topology, a Baire measurable correspondence colouring
(DP-colouring); no assumption is made on in-degrees. These colourings come from a
single Borel family of partial colourings indexed by \(\N^\N\), by
choosing the parameter generically; this is a category analogue of the
randomized colourings of Bernshteyn, Hou, Shinko and Weilacher. Instead
of colours, the construction commits to finite rules that compute the colour of a point from the colours of
finitely many points further along the orientation.
\end{abstract}

\maketitle
\enlargethispage{3pt}

%======================================================================
\section{Introduction}\label{sec:intro}
%======================================================================

\subsection{Background}
Let \(F_1,\dots,F_n\) be functions from a set \(X\) to itself, and let
\(G_F\) be the graph on \(X\) in which distinct points \(x,y\) are adjacent
if \(y=F_i(x)\) or \(x=F_i(y)\) for some \(i\). If every edge is oriented
from a point to its image, every point has out-degree at most \(n\).
Hence every finite subgraph has a vertex of degree at most \(2n\), so
finite subgraphs are \((2n+1)\)-colourable \cite[Fact~1.5]{Pal}, and by
the compactness theorem of de Bruijn and Erd\H{o}s~\cite{dBE}, the graph
\(G_F\) has chromatic number at most \(2n+1\). The maps
\(x\mapsto x+i\), \(1\le i\le n\), on \(\Z/(2n+1)\) generate the complete
graph on \(2n+1\) vertices, so the bound is optimal \cite[p.~48]{KM}.

Descriptive graph combinatorics studies such questions when \(X\) is a
standard Borel space and the colourings are required to be definable;
we refer to the surveys~\cite{KM,Pik21}. For Borel functions \(F_i\), the
study of the Borel chromatic number of \(G_F\) was initiated by Kechris,
Solecki and Todor\v{c}evi\'c~\cite{KST}, who showed that for a single
Borel function it is either at most \(3\) or countably infinite
\cite[Theorem~5.1]{KST}. Both cases occur (see
\cite[Example~5.2]{KM}), so a Borel bound has to be conditional. The
question whether finite Borel chromatic number always implies Borel
chromatic number at most \(2n+1\) was raised, in a somewhat more
restricted form, in~\cite[Problem~4.9]{KST}; in the general form
of~\cite[Problem~5.8]{KM} it is still open.
Palamourdas~\cite[Theorems~6.1 and~7.1]{Pal} settled the case \(n=2\)
and obtained the bound \(8\) for \(n=3\). For general \(n\), the
quadratic bound of Palamourdas~\cite[Lemma~5.1]{Pal}
(see also~\cite[Theorem~1.1]{Wa25}) was improved by Meehan and
Palamourdas~\cite[Corollary~2.4]{MP} for \(n\ge4\) and, more recently, by Wang
to \(O(n^{3/2})\)~\cite[Theorem~1.1]{Wang}. When the \(F_i\) are uniformly
bounded-to-one, Chen~\cite[Theorem~1.3]{Chen} proved that \(G_F\) always
has a Borel proper \((2n+1)\)-colouring. In the Borel setting the bound
\(2n+1\) is attained even by acyclic graphs generated by \(n\) Borel
functions, by a theorem of Marks~\cite{Ma16}; see \cite[p.~48]{KM}.

The situation is different if definability is only required off a
small set. Recall that \(\chiBM(G)\) is the least cardinality of a Polish
space \(Y\) for which there is a Baire measurable proper colouring
\(c\colon X\to Y\) of \(G\), defined on \emph{all} of \(X\). For a Borel
probability measure \(\nu\) on \(X\), the number \(\chi_\nu(G)\) is defined
in the same way using \(\nu\)-measurable colourings, and
\(\chiM(G)=\sup_\nu\chi_\nu(G)\) \cite[p.~18]{KM}. Kechris and Marks
asked the following.

\begin{problem}[{\cite[Problem~5.14]{KM}}]\label{prob:KM}
Let \(F_1,\dots,F_n\) be Borel functions on a Polish space \(X\). Is it
true that \(\chiBM(G_F)\le2n+1\) and \(\chiM(G_F)\le2n+1\)?
\end{problem}

The answer was known to be positive for \(n=1\), by a theorem of
Miller~\cite[Theorem~2.3]{M08}, and for \(n=2\), by work of Miller and
Palamourdas~\cite{M08}, \cite[Theorem~8.8]{Pal}; see
\cite[Theorem~5.13]{KM}. For general \(n\), the same work gives the bound
\((n+1)(n+2)/2\) for both \(\chiBM\) and \(\chiM\)
\cite[Theorem~5.13(iv)]{KM}, and a theorem of Conley and
Miller~\cite[Theorem~B]{CM} gives \(\chiBM(G_F)\le4n+1\) when \(G_F\) is
locally finite; see \cite[Theorem~5.15]{KM}. Baire measurable colourings
of locally finite graphs have been studied extensively; see, for
instance, \cite{CMTD,We} and the surveys cited above. When the \(F_i\) are uniformly
bounded-to-one, Chen's theorem gives Borel, hence Baire measurable and
measurable, \((2n+1)\)-colourings.

The author answered the measure half of Problem~\ref{prob:KM}
positively for every \(n\) in~\cite{PG}. Bernshteyn, Hou, Shinko and
Weilacher~\cite{BHSW} then gave a short proof of a stronger, randomized
statement: there is a random Borel \((2n+1)\)-colouring in which each
fixed edge is properly coloured almost surely \cite[Theorem~7]{BHSW};
the measure case follows by Fubini's theorem. In the measure-preserving
and bounded-to-one case, Higgins, Spaas and Tenenbaum had obtained the
bound \(2n+1\) for the approximate measurable chromatic
number~\cite[Theorem~C]{HST}. The arguments of~\cite{PG} and~\cite{BHSW}
bound the probability that a point is badly coloured and sum these
bounds; meager sets admit no such quantitative control. For graphs of
bounded degree, randomized local algorithms are known to yield Baire
measurable colourings as well~\cite[Theorem~2.14]{Be23}, but the graphs
\(G_F\) need not even be locally countable: a point may have uncountably
many preimages. To our knowledge, the Baire half of
Problem~\ref{prob:KM} remained open for every \(n\ge3\).

\subsection{Results}
We answer the Baire half of Problem~\ref{prob:KM} positively.

\begin{theorem}\label{thm:main}
Let \(F_1,\dots,F_n\) be Borel functions from a Polish space \(X\) to
itself. Then there is a proper colouring \(c\colon X\to\{1,\dots,2n+1\}\)
of \(G_F\) such that every colour class has the Baire property. Moreover,
\(c\) is Borel on a comeager Borel set. In particular,
\(\chiBM(G_F)\le2n+1\).
\end{theorem}

Together with~\cite{PG}, Theorem~\ref{thm:main} settles
Problem~\ref{prob:KM}. The colouring is proper on all of \(X\); only its
definability holds up to a meager set. No assumption is made on the
fibres of the \(F_i\).

The proof uses neither that the arrows come from functions nor that the
constraint along an edge is equality. A \emph{Borel correspondence} on a
Borel orientation \(\vec G\) of a graph assigns, in a Borel way, to every
arrow \(x\to y\) an injective partial map \(\mu_{xy}\) from
\([q]=\{1,\dots,q\}\) to itself, where \(q\) is the number of colours, and
a map \(c\) \emph{respects} the arrow \(x\to y\) if
\(c(y)\ne\mu_{xy}(c(x))\). Maps that respect every arrow are the
correspondence colourings, or DP-colourings, of Dvo\v{r}\'ak and
Postle~\cite[Definition~2]{DP}; when every \(\mu_{xy}\) is the identity,
they are exactly the proper colourings. For finite graphs, the
degeneracy argument above also gives correspondence colourings with
\(2n+1\) colours~\cite{BKP}. Precise definitions are given in
Section~\ref{sec:arrows}. We prove the following category analogue
of~\cite[Theorem~7]{BHSW}.

\begin{theorem}\label{thm:general}
Let \(X\) be a standard Borel space, let \(\vec G\) be a Borel orientation
of a Borel graph on \(X\) in which every point has out-degree at most
\(n\), and let \(\mu\) be a Borel correspondence on \(\vec G\) with
\(q=2n+1\). There are a Borel set \(\mathcal D\subseteq\N^\N\times X\) and a
Borel map \(d\colon\mathcal D\to[q]\) such that:
\begin{enumerate}
\item for every \(x\in X\), the set \(\{p\in\N^\N:(p,x)\in\mathcal D\}\) is
open and dense;
\item for every \(p\in\N^\N\), the map \(d(p,\cdot)\) is the restriction to
\(\mathcal D_p=\{x:(p,x)\in\mathcal D\}\) of a map \(X\to[q]\) that respects
every arrow.
\end{enumerate}
Consequently, for every Polish topology on \(X\) generating its Borel
structure, there are a map \(c\colon X\to[q]\) respecting every arrow and
a comeager Borel set \(X_0\subseteq X\) such that \(c|_{X_0}\) is Borel; in
particular, every colour class \(c^{-1}(i)\) has the Baire property.
\end{theorem}

In the randomized colourings of~\cite{BHSW}, each edge is respected
almost surely. Here every edge is respected for every value of the
parameter, at the price that each point is coloured only for an open
dense set of parameters. The family \(d\) is defined without reference to
any topology on \(X\), so a single Borel family serves all compatible
Polish topologies at once. No assumption on the Borel chromatic number is needed.

For proper colourings and a fixed topology, Theorem~\ref{thm:general}
adds nothing to Theorem~\ref{thm:main}. Indeed, given a Borel
orientation of out-degree at most \(n\), let \(F_i(x)\) be the \(i\)-th
successor of \(x\) in a fixed Borel linear order of \(X\) if it exists, and
\(F_i(x)=x\) otherwise. By the Lusin--Novikov uniformization
theorem~\cite[Theorem~18.10]{Ke} the maps \(F_i\) are Borel, the arrows
are exactly the pairs \((x,F_i(x))\) with \(F_i(x)\ne x\), and so the
underlying graph is \(G_F\). The additional content of
Theorem~\ref{thm:general} lies in the correspondence constraints and in
the uniformity in the topology. The former yields, for instance, list
colourings.

\begin{corollary}\label{cor:lists}
Let \(X\) be a Polish space, let \(\vec G\) be a Borel orientation of a
Borel graph on \(X\) in which every point has out-degree at most \(n\),
and let \(\mathcal L\) assign to each \(x\in X\) a set
\(\mathcal L(x)\subseteq\N\) with at least \(2n+1\) elements, such that
\(\{(x,k):k\in\mathcal L(x)\}\) is Borel. Then there is a proper colouring
\(c\colon X\to\N\) such that \(c(x)\in\mathcal L(x)\) for every \(x\in X\),
every colour class of \(c\) has the Baire property, and \(c\) is Borel on
a comeager Borel set.
\end{corollary}

The Borel version of the question, \cite[Problem~5.8]{KM}, remains open;
our argument uses category in an essential way, through a generic choice
of moves.

\subsection{Outline of the proof}\label{sec:idea}
Without definability requirements, the bound \(2n+1\) follows from a
counting argument and compactness. Each point has at most \(n\)
successors, whereas in a minimal finite set \(T\) that cannot be coloured,
every point would have to lose at least \(n+1\) colours to its
predecessors in \(T\) (Lemma~\ref{lem:count}); counting the arrows inside
\(T\) in two ways gives \((n+1)|T|\le n|T|\), which is absurd. The
difficulty is to carry out this argument in a Borel way off a meager
set: a point may have uncountably many predecessors, all of which must
avoid its colour, and in general these predecessors cannot even
be enumerated by countably many Borel partial functions.

\subsubsection*{Rules instead of colours}
Let \(n=1\) and let \(F\) be the constant map with value \(y\). If the
points \(x\ne y\) are coloured independently, they may use all three
colours and leave none for \(y\). Instead, give every \(x\ne y\) the rule
\[
  c(x)=\begin{cases} 2 & \text{if } c(y)=1,\\ 1 & \text{otherwise.}\end{cases}
\]
These rules are compatible with one another and with every colour of
\(y\). The example illustrates the two main ideas of the proof. First,
we commit to rules rather than to colours: a rule at a point \(v\) reads
the colours of finitely many points further along the orientation and
outputs a colour. If the rules are compatible for \emph{every} input,
they never need to be revised, and installing them never requires
looking at the predecessors of a point. Second, the constraints imposed
in order to decide a point, which we call \emph{requests}, are of two
kinds. To make a point \(x\) without a rule end up with colour \(1\), it
suffices to give it the rule above and to require that \(y\)
\emph{avoid} the colour \(1\); there is no need to choose between \(2\)
and \(3\). To guarantee a prescribed output of an
installed table, we fix its inputs exactly. A \emph{soft} request (``avoid this colour'') is much
less costly than a \emph{hard} one (``take exactly this colour''), and
this difference is what keeps the cost of deciding a single point
finite.

\subsubsection*{Moves}
The colouring is built through a sequence of \emph{moves}, each chosen
from a countable menu. A move installs rules, called \emph{tables}, at a
Borel set of points, typically infinitely many at once, and never
changes a table installed earlier. After a finite history \(\sigma\) of
moves, let \(\Sol_\sigma\) be the set of all colourings, measurable or
not, that respect every arrow and obey the tables installed so far, and
let \(P_\sigma(x)\) be the set of colours that \(x\) can still take. A
category argument (Proposition~\ref{prop:goal}) reduces
Theorem~\ref{thm:general} to three properties: \(\Sol_\sigma\) is
nonempty (it is automatically closed); \(P_\sigma(x)\) depends on \(x\) in
a Borel way; and every history can be extended by finitely many moves so
that a given point has a single possible colour. Each of them meets an
obstacle, which is overcome as follows.
\begin{enumerate}
\item \emph{Tables can leave a point without colours.} A point without a
table may have \(n\) successors and \(n+1\) predecessors with tables, and
be left with no colour. We therefore maintain a weight \(h\) on the
points without tables, satisfying a fractional version of the count
above (Section~\ref{sec:state}); it keeps \(\Sol_\sigma\) nonempty.
Installing tables at a finite set may force tables at further points,
but only at a uniformly bounded number of them (Lemma~\ref{lem:wave}).
\item \emph{Requests propagate.} To fix the colour of a point we may have
to fix the inputs of a table, then the inputs of the tables at those
inputs, and so on. This propagation is controlled by a nonnegative
matrix whose powers decay exponentially (Sections~\ref{sec:kernel}
and~\ref{sec:requests}). This decay shows that a single point generates only finitely many requests, so
that its possible colours can be read off a finite set.
\item \emph{Moves must be countable, but act everywhere.} The category
argument needs a countable menu of moves at each history, while there
are uncountably many places where one may want to install tables. A move
labels the binary strings of a fixed length, and a proposed installation
is carried out exactly when the codes of its points carry the right
labels (Section~\ref{sec:menu}). Installations made by the same move do
not interfere, and the new dependencies they create are spaced far
apart, so that the decay of the matrix survives.
\end{enumerate}
The labels play the role of the random bits of~\cite[Lemma~8]{BHSW}.
The passage from a generic parameter to a Baire measurable colouring,
through the Kuratowski--Ulam theorem, is a familiar scheme;
see~\cite[Lemma~2.6]{M08} and~\cite[Lemma~8.6]{Pal}, with a parameter
in \(2^\N\), as well as~\cite[proof of Theorem~B]{CM} and~\cite[proof of
Theorem~4.8(b)]{CJMSTD}.

\subsection{Organization of the paper}
After the preliminaries and the category argument
(Sections~\ref{sec:prelim}--\ref{sec:category}), we describe histories,
requests and moves (Sections~\ref{sec:state}--\ref{sec:moves}).
Section~\ref{sec:force} shows how to force a prescribed colour from a
finite certificate, and Section~\ref{sec:end} completes the proofs.

%======================================================================
\section{Preliminaries}\label{sec:prelim}
%======================================================================

\subsection{Descriptive set theory}
We follow~\cite{Ke}. Besides basic facts about standard Borel spaces, we
use two theorems.
\begin{itemize}
\item \emph{Lusin--Novikov uniformization theorem}
\cite[Theorem~18.10]{Ke}: if \(P\subseteq Y\times Z\) is a Borel subset of
a product of standard Borel spaces and every section
\(P_y=\{z:(y,z)\in P\}\) is countable, then the projection of \(P\) to
\(Y\) is Borel and \(P\) is the union of the graphs of countably many
Borel partial functions with Borel domains.
\item \emph{Kuratowski--Ulam theorem} \cite[Theorem~8.41]{Ke}: if \(Y,Z\)
are Polish spaces and \(P\subseteq Y\times Z\) has the Baire property,
then \(P\) is comeager if and only if \(P_y\) is comeager for comeagerly
many \(y\in Y\), if and only if \(P^z=\{y:(y,z)\in P\}\) is comeager for
comeagerly many \(z\in Z\).
\end{itemize}

Throughout, \(X\) is a standard Borel space. We fix a Borel injection
\(\pi\colon X\to2^\N\) (see \cite[Theorem~15.6]{Ke}) and order \(X\) by
\(x<y\) if and only if \(\pi(x)\) precedes \(\pi(y)\) lexicographically;
this is a Borel linear order. A finite subset of \(X\) is identified with
its increasing enumeration, so the finite subsets of \(X\) form a
standard Borel space \([X]^{<\N}\), a Borel subset of
\(\bigsqcup_kX^k\). When we say that a finite set, or a finite
structure on a finite set, depends on a parameter in a Borel way, we
mean Borel measurability with respect to this coding.

\subsection{Oriented graphs and correspondences}\label{sec:arrows}
For the rest of the paper we fix \(n\ge1\), put \(q=2n+1\) and
\([q]=\{1,\dots,q\}\), and fix the following data on \(X\).

\begin{itemize}
\item A Borel set \(\vec G\subseteq X\times X\) of \emph{arrows}, disjoint
from the diagonal, such that \((x,y)\in\vec G\) implies \((y,x)\notin\vec G\),
and such that every point \(x\) has at most \(n\) \emph{successors},
that is, points \(y\) with \((x,y)\in\vec G\). We write \(x\to y\) for
\((x,y)\in\vec G\). A point may have arbitrarily many, possibly
uncountably many, \emph{predecessors}.
\item A \emph{Borel correspondence} \(\mu\): to each arrow \(x\to y\) it
assigns an injective partial map \(\mu_{xy}\) from \([q]\) to \([q]\), so
that \(\{(x,y)\in\vec G:\mu_{xy}(i)=j\}\) is Borel for all \(i,j\in[q]\).
\end{itemize}

The underlying graph \(G\) joins \(x\) and \(y\) when \(x\to y\) or
\(y\to x\); thus \(\vec G\) is a Borel orientation of \(G\) with out-degree
at most \(n\). A map \(c\) defined on a set containing \(x\) and \(y\)
\emph{respects} the arrow \(x\to y\) if \(c(y)\ne\mu_{xy}(c(x))\), a
condition which holds automatically when \(\mu_{xy}(c(x))\) is undefined.
More generally, a condition \(j\ne\mu_{xy}(i)\) is regarded as true when
\(\mu_{xy}(i)\) is undefined, and an undefined \(\mu_{xy}(i)\) contributes
nothing to a set such as \(\{\mu_{uy}(c(u))\}\). A
\emph{\(\mu\)-colouring} of a set \(Y\subseteq X\) is a map \(Y\to[q]\)
respecting every arrow with both ends in \(Y\). When every \(\mu_{xy}\) is
the identity, \(\mu\)-colourings are proper colourings of \(G\).

\begin{remark}\label{rem:mu}
Only one property of \(\mu\) will be used: once the colour of one end of
an arrow is fixed, at most one colour is excluded at the other end.
Indeed, if the tail \(x\) has colour \(i\), the head \(y\) may not take
\(\mu_{xy}(i)\), and if the head has colour \(j\), the tail may not take
\(\mu_{xy}^{-1}(j)\).
\end{remark}

By the Lusin--Novikov theorem applied to \(\vec G\), there are Borel
partial maps \(\suc_i\colon X\to X\), \(i\in[n]=\{1,\dots,n\}\), with Borel
domains such that the successors of \(x\) are
\(\suc_1(x)<\suc_2(x)<\dots\). For a finite word \(w=i_1\cdots i_k\) over
\([n]\) we write \(\suc_w=\suc_{i_k}\circ\dots\circ\suc_{i_1}\); the empty
word gives the identity.

A \emph{path} is a sequence \(x_0\to x_1\to\dots\to x_k\) with \(k\ge0\);
its \emph{length} is \(k\), and \(x_k\) is \emph{reachable} from \(x_0\). The
points reachable from \(x\) are the points \(\suc_w(x)\), so there are
countably many of them. The \emph{forward ball} of radius \(k\) around a
set \(S\) is the set of endpoints of paths of length at most \(k\)
starting in \(S\); for a single point it has at most
\(1+n+\dots+n^k\) elements.

Two points are in the same \emph{component} if each is reachable from the
other; components are the strongly connected components of \(\vec G\).
An arrow is \emph{internal} if its ends lie in the same component, and
\emph{external} otherwise. The \emph{internal forward ball} is defined
like the forward ball, using internal arrows only. For distinct
components \(C,D\) we say that \(D\) is \emph{below} \(C\) if some path
leads from \(C\) to \(D\). This is a strict partial order, which need not
be well founded. We shall only use it on finite sets of components, and
every finite set of components can be listed so that each component
comes after all the listed components below it.

\begin{lemma}\label{lem:components}
\begin{enumerate}
\item The relation ``\(x\) and \(y\) lie in the same component'' is a
Borel equivalence relation with countable classes.
\item There are Borel maps enumerating, for each \(x\), the component of
\(x\) and the set of \emph{internal predecessors} of \(x\), that is, the
points \(u\) with an internal arrow \(u\to x\).
\end{enumerate}
\end{lemma}

\begin{proof}
The point \(y\) lies in the component of \(x\) if and only if
\(y=\suc_w(x)\) and \(x=\suc_{w'}(y)\) for some words \(w,w'\); this is a
countable union of Borel conditions, and the class of \(x\) is contained
in the countable set \(\{\suc_w(x)\}\). If \(u\to x\) is internal, then
\(u\) is reachable from \(x\), so the internal predecessors of \(x\) are
exactly the points \(\suc_w(x)\) such that \(\suc_w(x)\to x\). Both sets are
thus enumerated by words.
\end{proof}

\begin{remark}\label{rem:external}
The external predecessors of a point cannot be enumerated in a Borel
way in general, as there may be uncountably many of them. They are never
needed: every construction below looks forward along arrows, or inside a
single component.
\end{remark}

\subsection{Two counting lemmas}
A point that cannot be coloured has at most \(n\) colours excluded by
its successors, and therefore at least \(n+1\) colours excluded by its
predecessors. The following two lemmas make this precise.

\begin{lemma}[Basic count]\label{lem:count}
Let \(Y\subseteq X\), let \(\varphi\colon Z\to[q]\) be a map on a set
\(Z\subseteq X\) disjoint from \(Y\), let \(\vec H\) be a set of arrows
each of which has at least one end in \(Y\) and both ends in \(Y\cup Z\),
and for \(y\in Y\) let \(E(y)\subseteq[q]\). Suppose that there is no map
\(\psi\colon Y\to[q]\) such that \(\psi(y)\notin E(y)\) for all \(y\in Y\)
and \(\psi\cup\varphi\) respects every arrow of \(\vec H\). Then there is a
finite nonempty set \(T\subseteq Y\) such that every \(y\in T\) satisfies
\[
  \#\{u\in T\cup Z:\ (u\to y)\in\vec H\}+|E(y)|\ \ge\ n+1 .
\]
\end{lemma}

\begin{proof}
Each of the conditions on \(\psi\) involves one or two coordinates, so it
defines a clopen subset of the compact space
\([q]^Y\). By compactness there is a finite set \(T\subseteq Y\) such that
there is no map \(\psi\colon T\to[q]\) that avoids \(E\) on \(T\) and such
that \(\psi\cup\varphi\) respects the arrows of \(\vec H\) with both ends
in \(T\cup Z\); as every condition mentions a point of \(Y\), we have
\(T\ne\varnothing\). Choose such a \(T\) minimal and let \(y\in T\). By
minimality there is a map on \(T\setminus\{y\}\) satisfying all the
conditions that do not involve \(y\), and it cannot be extended to \(y\).
Each of the at most \(n\) arrows of \(\vec H\) leaving \(y\) excludes at
most one colour at \(y\) (Remark~\ref{rem:mu}), so at least \(n+1\) colours are either excluded
by arrows of \(\vec H\) entering \(y\) from \(T\cup Z\), each of which
excludes at most one colour, or belong to \(E(y)\).
\end{proof}

The second count is a fractional version of the first. For
\(g\colon X\to[0,1]\) and \(y\in X\) put
\begin{equation}\label{eq:Sigma}
  \Sigma_g(y)=\inf\Big\{g(u_1)+\dots+g(u_j)+(n+1-j)\Big\},
\end{equation}
where the infimum is taken over all \(j\le n+1\) and all distinct
internal predecessors \(u_1,\dots,u_j\) of \(y\). Thus \(\Sigma_g(y)\) is
the least total weight of \(n+1\) internal predecessors of \(y\), where a
missing predecessor counts as \(1\). If \(g\) takes finitely many values,
the infimum is attained.

\begin{lemma}[Weighted count]\label{lem:wcount}
Let \(\frac1{n+1}<a<\frac1n\) and let \(g\colon X\to[0,1]\) satisfy
\(g(y)\le a\,\Sigma_g(y)\) for every \(y\in X\). Let \(T\subseteq X\) be
finite and, for \(y\in T\), let \(k(y)\ge0\) be an integer such that
\(y\) has at least \(n+1-k(y)\) distinct internal predecessors in
\(T\cup\{g=0\}\). Then
\[
  (1-na)\sum_{y\in T}g(y)\ \le\ a\sum_{y\in T}k(y).
\]
In particular, if \(k\equiv0\) then \(g\) vanishes on \(T\).
\end{lemma}

\begin{proof}
If \(k(y)\ge n+1\), then \(g(y)\le1<(n+1)a\le a\,k(y)\). Otherwise choose
\(n+1-k(y)\) of the given predecessors of \(y\) and pad with \(k(y)\)
ones; since the chosen predecessors outside \(T\) have weight \(0\),
\[
  g(y)\ \le\ a\Big(\sum_{u}g(u)+k(y)\Big),
\]
where \(u\) runs over the chosen predecessors that lie in \(T\). Sum over
\(y\in T\). A point \(u\in T\) is chosen at most once for each of its at
most \(n\) successors, so the terms \(g(u)\) add up to at most
\(n\sum_Tg\). Hence \(\sum_Tg\le a\,n\sum_Tg+a\sum_Tk\).
\end{proof}

%======================================================================
\section{Generic decisions}\label{sec:category}
%======================================================================

This section isolates the category argument. It reduces
Theorem~\ref{thm:general} to the construction of a tree of closed sets
of \(\mu\)-colourings in which every point can be decided by finitely
many further steps. We give \([q]^X\) the product topology, in which it
is compact.

\begin{proposition}\label{prop:goal}
For each \(\sigma\in\N^{<\N}\) let \(\Sol_\sigma\subseteq[q]^X\) be a set of
\(\mu\)-colourings of \(X\), and suppose that
\(\Sol_\tau\subseteq\Sol_\sigma\) whenever \(\tau\) extends \(\sigma\). Put
\(P_\sigma(x)=\{c(x):c\in\Sol_\sigma\}\), and say that \(\sigma\)
\emph{decides} \(x\) if \(P_\sigma(x)\) has exactly one element. Assume:
\begin{enumerate}
\item each \(\Sol_\sigma\) is nonempty and closed;
\item for every \(\sigma\) and \(i\in[q]\) the set \(\{x\in X:i\in
P_\sigma(x)\}\) is Borel;
\item for every \(\sigma\) and \(x\) some extension of \(\sigma\) decides
\(x\).
\end{enumerate}
Then the conclusion of Theorem~\ref{thm:general} holds.
\end{proposition}

\begin{proof}
For \(p\in\N^\N\) write \(p|m\) for the sequence of its first \(m\)
terms, and let
\[
  \mathcal D=\{(p,x)\in\N^\N\times X:\ p|m\text{ decides }x\text{ for
  some }m\}.
\]
If \(p|m\) and \(p|m'\) both decide \(x\), they assign it the same colour,
because \(\Sol_{p|\max(m,m')}\) is nonempty and contained in both
\(\Sol_{p|m}\) and \(\Sol_{p|m'}\). Let \(d(p,x)\) be this colour. Thus
\(d(p,x)=i\) if and only if \(P_{p|m}(x)=\{i\}\) for some \(m\). By (2),
\(\mathcal D\) and \(d\) are Borel; so far, no topology on \(X\) has been
used.

For fixed \(x\) the section \(\{p:(p,x)\in\mathcal D\}\) is the union of
the basic open sets \([\sigma]=\{p:\sigma\subseteq p\}\) over all \(\sigma\)
deciding \(x\), so it is open, and it is dense by (3). For fixed \(p\)
the sets \(\Sol_{p|m}\) form a decreasing sequence of nonempty closed
subsets of \([q]^X\), so there is a \(\mu\)-colouring \(c_p\) in their
intersection. If \(p|m\) decides \(x\), then
\(c_p(x)\in P_{p|m}(x)=\{d(p,x)\}\). Hence \(d(p,\cdot)\) is the
restriction of \(c_p\) to \(\mathcal D_p=\{x:(p,x)\in\mathcal D\}\), and
in particular it respects every arrow with both ends in
\(\mathcal D_p\).

Now fix a Polish topology on \(X\) generating its Borel structure. Then
\(\mathcal D\) is a Borel subset of the Polish space \(\N^\N\times X\), all
of whose sections \(\{p:(p,x)\in\mathcal D\}\) are comeager. By the
Kuratowski--Ulam theorem \(\mathcal D\) is comeager, and therefore its
section \(\mathcal D_p\) is comeager for comeagerly many \(p\). Fix such a
\(p\) and put \(X_0=\mathcal D_p\) and \(c=c_p\). Then \(X_0\) is a comeager
Borel set, \(c|_{X_0}=d(p,\cdot)\) is Borel, and for every \(i\) the set
\(c^{-1}(i)\) differs from the Borel set \(\{x\in X_0:d(p,x)=i\}\) by a
subset of the meager set \(X\setminus X_0\); so it has the Baire property.
\end{proof}

\begin{remark}
In our construction, \(\sigma\) will code a finite sequence of
\emph{moves}, each chosen from a countable menu depending on the moves
made so far, and \(\Sol_\sigma\) will be the set of \(\mu\)-colourings
obeying the tables installed by these moves. The role played by
probability in~\cite{BHSW} is played here by the freedom to choose the
next move: we never need a lower bound on the probability of a good
choice, only that a good choice remains available after every finite
history.
\end{remark}

%======================================================================
\section{The data of a history}\label{sec:state}
%======================================================================

Fix once and for all real numbers
\[
  \frac1{n+1}<a_0<a_1<a_2<\dots<b<\frac1n .
\]
The lower bound ensures that the constant weight \(1\) satisfies
\eqref{eq:W} below at the empty history; the upper bound makes the factor
\(1-na\) in Lemma~\ref{lem:wcount} positive; the strict increase
leaves room at every move, which is used in Lemma~\ref{lem:wave}; and
\(b\) is a common upper bound used by the matrices of
Section~\ref{sec:kernel}.

Histories and the data they carry are defined by recursion on the
length. A \emph{history} \(\sigma\) of length \(m\) carries three pieces of
Borel data: a set of installed points with their tables, a weight, and
a matrix \(M\). They are subject to conditions (T), (W) and (K) of
Definitions~\ref{def:T}, \ref{def:W} and~\ref{def:K}. There is a single
history of length \(0\), the \emph{empty history}, whose data are given
below and in Section~\ref{sec:kernel}. If \(\sigma\) is a history of length
\(m\) whose data satisfy (T), (W) and (K), the \emph{moves} at \(\sigma\) are
the elements of the menu constructed in the proof of
Proposition~\ref{prop:menu}, with all auxiliary choices fixed for
\(\sigma\). Appending a move to \(\sigma\) gives a
history of length \(m+1\), whose data are produced by the move and again
satisfy (T), (W) and (K). By induction on the length, the data of
every history satisfy these conditions. Until Section~\ref{sec:moves} we
only use this fact.

\subsection{Tables and weights}

\begin{definition}[Tables]\label{def:T}
Condition~(T) asks for the following data. A Borel set \(B\subseteq X\)
of \emph{installed} points; the other points are \emph{fresh}. For each
\(v\in B\), a finite set \(D_v\subseteq X\) of \emph{inputs}, all of which
lie in components below the component of \(v\), and a function
\[
  f_v\colon[q]^{D_v}\to[q],
\]
the \emph{table} at \(v\), such that \(v\mapsto(D_v,f_v)\) is Borel. A map
\(c\) \emph{obeys} the table at \(v\) if \(c(v)=f_v(c|_{D_v})\). The sizes
\(|D_v|\) and the numbers of installed internal predecessors of points
are bounded by constants depending on the history. Finally, the tables
are \emph{legal}: for every component \(C\) and every map
\(\eta\colon X\setminus C\to[q]\), the values
\(\hat\eta(v)=f_v(\eta|_{D_v})\), \(v\in B\cap C\), satisfy
\begin{align}
  \hat\eta(w)&\ne\mu_{vw}(\hat\eta(v))&&\text{for every arrow } v\to w
  \text{ with } v,w\in B\cap C,\tag{L1}\label{eq:L1}\\
  \eta(y)&\ne\mu_{vy}(\hat\eta(v))&&\text{for every arrow } v\to y
  \text{ with } v\in B\cap C,\ y\notin C.\tag{L2}\label{eq:L2}
\end{align}
\end{definition}

Informally, the tables in a component never conflict with one another, or
with any colouring of the components below it. An external arrow is
constrained only in the component of its tail.

For a fresh point \(u\) we denote by \(J_u\) the set of its installed
\emph{internal neighbours}, that is, installed points \(v\) in the
component of \(u\) with \(u\to v\) or \(v\to u\). Its size is bounded by
\(n\) plus the bound on installed internal predecessors.

\begin{definition}[Weight]\label{def:W}
Condition~(W) asks for a Borel function \(h\colon X\to[0,1]\) with
finitely many values, vanishing exactly on \(B\), such that
\begin{equation}\label{eq:W}
   h(y)\ \le\ a_m\,\Sigma_h(y)\qquad\text{for every }y\in X,
\end{equation}
where \(m\) is the length of the history.
\end{definition}

We write \(\delta\) for the least positive value of \(h\), and put
\(\delta=1\) if \(h\equiv0\).

\begin{remark}
Installed points count as predecessors of weight \(0\), and missing
predecessors count as \(1\). Thus \eqref{eq:W} is a fractional form of
the basic count; for instance, no fresh point has \(n+1\) installed
internal predecessors. Counting a missing predecessor as \(1\) will
allow us to use the same inequality when some of the \(n+1\) excluded
colours come from outside the component, in the form of soft requests.
\end{remark}

The empty history has \(B=\varnothing\) and \(h\equiv1\), so (T) holds
trivially. Then \(\Sigma_h\equiv n+1\), and \eqref{eq:W} holds because
\((n+1)a_0>1\).

\begin{lemma}[Solvability]\label{lem:sol}
Assume that the data of a history of length \(m\) satisfy (T) and (W).
\begin{enumerate}
\item Let \(C\) be a component and \(\eta\colon X\setminus C\to[q]\). Then
there is \(\psi\colon C\to[q]\) obeying every table in \(C\) such that
\(\eta\cup\psi\) respects every arrow with tail in \(C\).
\item The set \(\Sol\) of \(\mu\)-colourings of \(X\) that obey all tables
is nonempty and closed in \([q]^X\).
\end{enumerate}
\end{lemma}

\begin{proof}
(1) Put \(\psi(v)=f_v(\eta|_{D_v})\) for \(v\in B\cap C\). Apply
Lemma~\ref{lem:count} with \(Y\) the set of fresh points of \(C\),
\(Z=X\setminus Y\), \(\varphi\) equal to \(\eta\) on \(X\setminus C\) and
to these values on \(B\cap C\), \(E\equiv\varnothing\), and \(\vec H\) the
set of arrows with tail in \(C\) and at least one end in \(Y\). By
\eqref{eq:L1} and~\eqref{eq:L2}, \(\varphi\) respects all arrows with tail in \(C\) and no end in
\(Y\). If the required extension did not exist, we would get a finite
nonempty set \(T\) of fresh points of \(C\), each with at least \(n+1\)
predecessors \(u\in T\cup Z\) such that \((u\to y)\in\vec H\). Such a \(u\)
lies in \(C\), so the arrow is internal and \(u\in T\cup B\). Since \(h\)
vanishes exactly on \(B\), Lemma~\ref{lem:wcount} with \(g=h\), \(a=a_m\)
and \(k\equiv0\) gives \(h=0\) on \(T\), which is absurd.

(2) Each condition ``\(c\) respects \(x\to y\)'' or ``\(c\) obeys the table
at \(v\)'' depends on finitely many coordinates, so \(\Sol\) is closed, and
by compactness it suffices to satisfy finitely many conditions at once.
The points they mention, including the inputs of the tables, lie in
finitely many components; list them as \(C_1,\dots,C_{k_0}\) so that each
comes after the listed components below it. Fix arbitrary values
outside \(C_1\cup\dots\cup C_{k_0}\), and colour \(C_1,C_2,\dots\) in turn by
(1), using as \(\eta\) the colouring built so far, extended arbitrarily.
The conditions at \(C_j\) only involve \(C_j\) and points below it, which
lie outside the list or among \(C_1,\dots,C_{j-1}\), so they are not
affected by the values later given to \(C_{j+1},\dots,C_{k_0}\). An arrow
entering \(C_j\) from another listed component is respected when the
component of its tail is treated.
\end{proof}

\begin{remark}
In the example of Section~\ref{sec:idea}, the rule given to each
\(x\ne y\) is a legal table with \(D_x=\{y\}\).
\end{remark}

\subsection{The kernel}\label{sec:kernel}
We use nonnegative matrices indexed by \(X\times X\) with finitely many
nonzero entries in each row, acting on finitely supported row vectors
from the right:
\[
  (wM)(y)=\sum_uw(u)M(u,y),\qquad \|w\|_1=\sum_u|w(u)|,\qquad
  \|M\|_\infty=\sup_u\sum_yM(u,y).
\]
Products of such matrices are again such matrices, and
\(\|wM\|_1\le\|w\|_1\|M\|_\infty\) and
\(\|MM'\|_\infty\le\|M\|_\infty\|M'\|_\infty\), all sums involved being
finite. We write \(e_y\) for the unit vector at \(y\), and inequalities
between vectors or matrices are meant entrywise. A \emph{step} of \(M\)
goes from \(u\) to a point \(y\) with \(M(u,y)>0\). Such a matrix is
\emph{Borel} if the map sending \(u\) to the finite set
\(\{(y,M(u,y)):M(u,y)>0\}\) is Borel.

\begin{definition}[Kernel]\label{def:K}
Condition~(K) asks for a Borel matrix \(M\) as above such that:
\begin{enumerate}
\item[(K1)] the number of nonzero entries in a row, and the entries
themselves, are bounded;
\item[(K2)] if \(M(u,y)>0\), then either \(u\to y\) is internal or \(y\)
lies in a component below that of \(u\); thus steps of \(M\) never lead
to a higher component;
\item[(K3)] \(M(u,y)\ge b\) for every arrow \(u\to y\);
\item[(K4)] for every fresh \(u\) and every installed \(v\),
\begin{align}
 M(u,\cdot)&\ \ge\ b\!\!\sum_{u\to y\ \mathrm{int}}\!\! e_y
   \;+\;\frac b{h(u)}\Big(\sum_{u\to y\ \mathrm{ext}}\! e_y
   \;+\;b^{-1}\sum_{v'\in J_u}\ \sum_{z\in D_{v'}}e_z\Big),\label{eq:fresh}\\
 M(v,\cdot)&\ \ge\ b^{-1}\sum_{z\in D_v}e_z ;\label{eq:inst}
\end{align}
\item[(K5)] there are \(A\ge1\) and \(0<r<1\) with
\(\|M^j\|_\infty\le A\,r^j\) for all \(j\ge0\).
\end{enumerate}
\end{definition}

At the empty history put \(M(u,y)=b\) for every arrow \(u\to y\) and
\(M(u,y)=0\) otherwise. There are no installed points, \(h\equiv1\) and
\(J_u=\varnothing\), so (K4) holds; every row sum is at most \(nb<1\), so
(K5) holds with \(A=1\) and \(r=nb\).
%======================================================================
\section{Deciding one point at a fixed history}\label{sec:requests}
%======================================================================

In this section we fix a history \(\sigma\) of length \(m\), whose data
satisfy (T), (W) and (K), and a point \(x\in X\). We write \(a=a_m\), and
\(\Sol_\sigma\) for the set \(\Sol\) of Lemma~\ref{lem:sol}. No tables are
installed in this section. From the data of \(\sigma\) we compute a finite
set \(R\ni x\) such that maps on \(R\) control the possible colours of \(x\)
at \(\sigma\) and at its extensions (Proposition~\ref{prop:force} and
Lemma~\ref{lem:formula}).

\subsection{Requests}
Let \(c\) be a colouring, for instance an element of \(\Sol_\sigma\). We
look for finitely many moves after which \(c(x)\) is the only possible
colour of \(x\). The constraints that these moves must enforce are
recorded as requests.

\begin{definition}[Requests]\label{def:requests}
A \emph{hard request} is a point \(y\); relative to \(c\), it asks that
\(y\) receive the colour \(c(y)\). A \emph{soft request} is an external
arrow \(u\to y\); relative to \(c\), it asks that \(y\) receive a colour
different from \(\mu_{uy}(c(u))\), so it excludes at most one colour at
\(y\). In both cases \(y\) is the \emph{location} of the request. Hard
requests are counted per point and soft requests per arrow: soft
requests along different arrows count separately, even if they exclude
the same colour. A component \emph{contains a request} if it contains the
location of a request.
\end{definition}

Requests are defined using points and arrows only; the colouring \(c\) is
used only in Section~\ref{sec:force}, to satisfy them. They arise as
follows. An installed point \(v\) can be controlled only through its
inputs, so a request located at \(v\) generates hard requests at all
points of \(D_v\). A fresh point \(u\) that is to be installed will
receive a table with output \(c(u)\). Its external successors \(y\) are
inputs of this table, and all that is needed from them is that they
avoid \(\mu_{uy}(c(u))\); this is a soft request along \(u\to y\). Its
installed internal neighbours \(v\in J_u\) must take the colours \(c(v)\),
because the new table has to respect the arrows between \(u\) and \(v\)
while it only knows the table at \(v\); this generates hard requests at
the points of \(D_v\). In the example of Section~\ref{sec:idea}, the same
arrow gives rise to a hard or to a soft request according to whether its
tail is installed.

The fresh points that must be installed are \(x\), if it is fresh, and
every fresh point that might otherwise be left without an available
colour. By Lemma~\ref{lem:count}, this can happen to a fresh point \(y\)
only if the soft requests located at \(y\), together with those internal
predecessors of \(y\) that are installed or are themselves to be
installed, exclude \(n+1\) colours. Other external arrows entering \(y\)
play no role: they are constrained only in the components of their
tails. This leads to the following definition.

\begin{definition}[Admissible sets]\label{def:admissible}
Given finite sets of hard and soft requests, let \(t(y)\) be the number of
soft requests located at \(y\). A finite set \(U\) of fresh points is
\emph{admissible} if every \(y\in U\) without a hard request satisfies
\begin{equation}\label{eq:feed}
  t(y)+\#\{u\in B\cup U:\ u\to y\text{ is internal}\}\ \ge\ n+1 .
\end{equation}
\end{definition}

\begin{lemma}\label{lem:largest}
For finite sets of requests there is a largest admissible set. It
contains every fresh point with a hard request, and it is contained in
the union of the finitely many components that contain a request.
\end{lemma}

\begin{proof}
Condition \eqref{eq:feed} is monotone in \(U\), so the union of two
admissible sets is admissible, and every set of fresh points with hard
requests is admissible. Let \(U\) be admissible and apply
Lemma~\ref{lem:wcount} to \(g=h\) and the set \(U\), with \(k(y)=t(y)\) if
\(y\) has no hard request and \(k(y)=n+1\) otherwise; recall that \(h\)
vanishes exactly on \(B\). We obtain
\[
  (1-na)\,\delta\,|U|\ \le\ (1-na)\sum_{y\in U}h(y)\ \le\
  a\Big(\sum_y t(y)+(n+1)\,\#\{\text{hard requests}\}\Big).
\]
Hence admissible sets have bounded size, and an admissible set of
maximal size contains every admissible set. If a component \(C\) contains
no request, then every \(y\in U\cap C\) has \(t(y)=0\) and no hard request,
and its internal predecessors lie in \(C\); so \(U\cap C\) satisfies the
hypothesis of Lemma~\ref{lem:wcount} with \(k\equiv0\), and is empty.
\end{proof}

\begin{definition}[Rounds]\label{def:rounds}
Start with a single hard request at \(x\). At each round, let \(U\) be
the largest admissible set for the current requests and \(V\) the set of
installed points at which a request is located, and add
\begin{itemize}
\item a soft request along every external arrow with tail in \(U\);
\item a hard request at every point of \(D_v\), for every \(v\in V\) and
for every \(v\in J_u\) with \(u\in U\).
\end{itemize}
\end{definition}

Requests are never removed. Since \eqref{eq:feed} becomes easier to
satisfy as requests are added, admissible sets remain admissible, so
\(U\) and \(V\) can only grow; each round is finite by
Lemma~\ref{lem:largest}. If \(U\) and \(V\) do not change from one round
to the next, the next round adds no requests, and nothing changes
afterwards. Lemma~\ref{lem:stable} shows that this happens after finitely
many rounds. The bound of Lemma~\ref{lem:largest} does not suffice for
this, since it grows with the number of requests; this is where the
matrix is needed.

\subsection{Termination of the rounds}

\begin{remark}\label{rem:K4}
Condition (K4) has the following reading. Give mass \(h(u)\) to a fresh
point \(u\) that has to be installed and mass \(b\) to an installed point
at which a request is located. By \eqref{eq:fresh}, such a \(u\) passes
mass \(b\,h(u)\) to each internal successor, mass \(b\), enough for a soft
request, to each external successor, and mass \(1\), enough for a hard
request, to each input of an installed internal neighbour; by
\eqref{eq:inst}, an installed point of mass \(b\) passes mass \(1\) to
each of its inputs. The factor \(1/h(u)\) is needed because a point of
small weight enters \(U\) easily but still generates requests of full
cost; since \(h\) has finitely many values, it does not affect (K1). A
fresh point enters \(U\) only when its internal predecessors in
\(B\cup U\) and its soft requests are heavy enough, and by \eqref{eq:W}
and \(a<b\) the coefficient \(b\) on internal arrows accounts for this.
These are lower bounds on entries, not a conservation law: row sums may
exceed \(1\), and only the decay (K5) matters. The proof of
Lemma~\ref{lem:stable} makes this precise.
\end{remark}

\begin{lemma}\label{lem:stable}
At every round,
\[
  |U|+|V|\ \le\ \frac{A}{(1-r)\min(\delta,b)} .
\]
Consequently the rounds stabilize after at most
\(1+A/((1-r)\min(\delta,b))\) rounds, a bound that is uniform in \(x\).
\end{lemma}

\begin{proof}
Fix a round and put
\[
  w=\sum_{u\in U}h(u)\,e_u+b\sum_{v\in V}e_v .
\]
We claim that \(w\le e_x+wM\). Every request other than the initial one
was generated at an earlier round by a point of the then current set
\(U\cup V\), which is still contained in the current \(U\cup V\). Every
point with a hard request lies in \(U\cup V\), by
Lemma~\ref{lem:largest}, and only coordinates in \(U\cup V\) need to be
checked. We distinguish three cases.

\emph{A point \(y\) with a hard request.} Here \(w(y)\le1\). If \(y=x\),
this is paid by \(e_x\). Otherwise, either \(y\in D_v\) for some
\(v\in V\), and \eqref{eq:inst} gives \(w(v)M(v,y)\ge b\cdot b^{-1}=1\), or
\(y\in D_v\) for some \(v\in J_u\) with \(u\in U\), and \eqref{eq:fresh}
gives \(w(u)M(u,y)\ge h(u)\cdot\frac b{h(u)}\cdot b^{-1}=1\).

\emph{A point \(y\in V\) with soft requests only.} A soft request along
\(u\to y\) has \(u\in U\), and \eqref{eq:fresh} gives
\(w(u)M(u,y)\ge h(u)\cdot\frac b{h(u)}=b=w(y)\).

\emph{A point \(y\in U\) without a hard request.} By \eqref{eq:feed} there
are distinct internal predecessors \(u_1,\dots,u_j\in B\cup U\) of \(y\)
and \(n+1-j\) soft requests along distinct external arrows
\(u'_l\to y\). These are \(n+1\) distinct points, and they contribute
to \((wM)(y)\) at least \(b\,h(u_l)\) each (this is \(0\) for
\(u_l\in B\)) and at least \(b\) each, respectively. By \eqref{eq:W} and
\(a<b\),
\[
  (wM)(y)\ \ge\ b\Big(\sum_lh(u_l)+(n+1-j)\Big)\ \ge\ b\,\Sigma_h(y)\
  \ge\ \frac ba\,h(y)\ \ge\ h(y)=w(y).
\]

Since \(M\) is nonnegative, iterating the claim gives
\(w\le e_x\sum_{j<\ell}M^j+wM^\ell\) for every \(\ell\). The vector \(w\)
is finitely supported, so \(\|wM^\ell\|_1\le\|w\|_1Ar^\ell\to0\), and
\[
  \min(\delta,b)\,(|U|+|V|)\ \le\ \|w\|_1\ \le\ \sum_{j\ge0}\|M^j\|_\infty
  \ \le\ \frac A{1-r}.
\]
Since \(U\) and \(V\) increase and are bounded, they stabilize, and then
so do the requests. More precisely, as long as the rounds have not
stabilized, \(|U|+|V|\) increases at each round, which gives the bound on
the number of rounds.
\end{proof}

\subsection{Certificates}
Henceforth \(U\), \(V\) and the requests denote their stabilized values.
Put
\[
  R=R_\sigma(x)=U\cup V\cup\{\text{locations of requests}\}\cup
  \bigcup_{u\in U}J_u .
\]
This finite set contains \(x\). The installed points of \(R\) are the
points of \(V\) and of the sets \(J_u\), \(u\in U\); for each of them, all
points of \(D_v\) carry hard requests and lie in \(R\). Every external
successor of a point of \(U\) carries a soft request and lies in \(R\).

\begin{definition}[Certificates]\label{def:certificate}
A \emph{certificate} for \((\sigma,x)\) is a map \(c\colon R\to[q]\) that
respects every arrow with both ends in \(R\) and obeys the table at every
installed point of \(R\).
\end{definition}

The restriction to \(R\) of any \(c\in\Sol_\sigma\) is a certificate. The
main step of the proof, Proposition~\ref{prop:force}, is a converse for
the colour of \(x\): for \emph{every} certificate \(c\), finitely many
moves leave \(c(x)\) as the only possible colour of \(x\). We do not claim
that every certificate extends to an element of \(\Sol_\sigma\).

%======================================================================
\section{Moves}\label{sec:moves}
%======================================================================

In this section we fix a history \(\sigma\) of length \(m\) whose data
satisfy (T), (W) and (K), keep the notation of the previous sections,
and put \(a=a_m\) and \(a'=a_{m+1}\). A move installs tables at many
places at once. We first treat a single block
(Sections~\ref{sec:seed} and~\ref{sec:block}), then a family of blocks
with pairwise disjoint patches (Sections~\ref{sec:many}
and~\ref{sec:kernelafter}), and finally construct the countable menu of
moves (Section~\ref{sec:menu}).

\subsection{One seed}\label{sec:seed}
\begin{definition}[Seeds]
A \emph{seed} is a nonempty finite set \(S\) of fresh points contained in
one component.
\end{definition}

Installing \(S\) means setting its weight to zero, after which the other
weights must be lowered to restore \eqref{eq:W}. Define
\(h_0=h\,\one_{X\setminus S}\) and
\[
  h_{t+1}(y)=\begin{cases} 0 & \text{if } y\in S,\\
  \min\big(h_t(y),\ a'\,\Sigma_{h_t}(y)\big) & \text{if } y\notin S.\end{cases}
\]
By induction, each \(h_t\) takes finitely many values and
\(h_{t+1}\le h_t\). Let \(g_S=\lim_th_t\), and say that a point \(y\)
\emph{drops} (under \(S\)) if \(g_S(y)<h(y)\). The decrease propagates
forward along internal arrows. Its total size is bounded because
\(na'<1\), and, because \(a<a'\), a point outside \(S\) drops only after
its internal predecessors have dropped by a definite total amount. Hence only
boundedly many points drop.

\begin{lemma}\label{lem:wave}
For every \(s\ge1\) there is an integer \(L\), depending on \(\sigma\) and
\(s\), such that for every seed \(S\) with \(|S|\le s\):
\begin{enumerate}
\item \(g_S\le h\), \(g_S=0\) on \(B\cup S\), and
\(g_S(y)\le a'\,\Sigma_{g_S}(y)\) for every \(y\in X\);
\item \(g_S\) differs from \(h\) at no more than \(L\) points, all of which
lie in the internal forward ball of radius \(L\) around \(S\);
\item all functions \(g_S\) with \(|S|\le s\) together take only
finitely many values, and \((S,y)\mapsto g_S(y)\) is Borel.
\end{enumerate}
\end{lemma}

\begin{proof}
(1) Clearly \(g_S\le h\) and \(g_S=0\) on \(B\cup S\). Let \(y\notin S\)
and fix distinct internal predecessors \(u_1,\dots,u_j\) of \(y\),
\(j\le n+1\). Then
\(g_S(y)\le h_{t+1}(y)\le a'\big(\sum_lh_t(u_l)+n+1-j\big)\) for all
\(t\); letting \(t\to\infty\) and then taking the infimum over the choice
of the \(u_l\) gives the claim.

(2) Put \(d_t=h-h_t\), a nondecreasing sequence of nonnegative
functions. For \(y\notin S\) the definition gives
\[
  d_{t+1}(y)=\max\big(d_t(y),\ h(y)-a'\,\Sigma_{h_t}(y)\big).
\]
Since \(h_t\) has finitely many values, \(\Sigma_{h_t}(y)\) is attained
at some choice \(u_1,\dots,u_j\). Let
\(\Xi=\sum_lh(u_l)+n+1-j\); then \(\Sigma_{h_t}(y)=\Xi-\sum_ld_t(u_l)\), and
\(h(y)\le a\,\Sigma_h(y)\le a\Xi\le a'\Xi\). Hence
\begin{equation}\label{eq:dstep}
  h(y)-a'\,\Sigma_{h_t}(y)\ \le\ a'\sum_ld_t(u_l)\ \le\
  a'\!\!\sum_{u\to y\ \mathrm{int}}\!\!d_t(u).
\end{equation}
Since \(d_0\le\one_S\) and \(d_{t+1}=h\le1\) on \(S\), induction on \(t\),
using that \(d_t\) increases with \(t\), gives
\[
  d_{t+1}(y)\ \le\ \one_S(y)+a'\!\!\sum_{u\to y\ \mathrm{int}}\!\!d_t(u)
  \qquad\text{for all }y .
\]
In particular, the support of \(d_{t+1}\) is contained in \(S\) together
with the successors of the support of \(d_t\), so each \(d_t\) has finite
support. Summing over \(y\), and using that every point has at most \(n\)
successors, we get \(\|d_{t+1}\|_1\le s+na'\|d_t\|_1\). Hence
\(\|d_t\|_1\le s/(1-na')\) for all \(t\), and by monotone convergence
\(\|h-g_S\|_1\le s/(1-na')\).

For a point \(y\) that drops, let \(\theta(y)\) be the least \(t\) with
\(h_t(y)<h(y)\). Points of \(B\) do not drop, and \(\theta(y)=0\) exactly
when \(y\in S\). Let \(y\notin S\) drop and put \(t=\theta(y)-1\). With the
choice and the notation above for this \(t\), we have
\(h(y)>a'(\Xi-\Delta)\), where \(\Delta=\sum_ld_t(u_l)\), while
\(h(y)\le a\Xi\) and \(h(y)\ge\delta\). Therefore
\[
  \sum_{u\to y\ \mathrm{int}}(h-g_S)(u)\ \ge\ \Delta\ >\
  \Xi-\frac{h(y)}{a'}\ \ge\ h(y)\Big(\frac1a-\frac1{a'}\Big)\ \ge\
  \delta\Big(\frac1a-\frac1{a'}\Big).
\]
Summing over all \(y\notin S\) that drop, and counting each \(u\) at most
\(n\) times, we see that there are at most
\(ns/\big((1-na')\delta(1/a-1/a')\big)\) of them. Consequently, at most
\[
  L=\Big\lceil s+\frac{ns}{(1-na')\,\delta\,(1/a-1/a')}\Big\rceil
\]
points drop. Moreover \(\Delta>0\) yields an internal predecessor \(u\) of
\(y\) with \(d_t(u)>0\), that is, a point \(u\) that drops with
\(\theta(u)<\theta(y)\). Following such predecessors backwards we obtain
a path of internal arrows through distinct points that drop, starting
in \(S\) and ending at \(y\). Hence every point that drops lies in the
internal forward ball of radius \(L\) around \(S\).

(3) Let \(K_S\) be the internal forward ball of radius \(L\) around \(S\).
Outside \(K_S\) we have \(h_t=h\) for all \(t\). For \(y\in K_S\), since all
weights are at most \(1\),
\[
  \Sigma_{h_t}(y)=\min_{\Lambda}\Big(\sum_{u\in\Lambda}h_t(u)+\rho_y(n+1-|\Lambda|)\Big),
\]
where \(\Lambda\) ranges over the sets of at most \(n+1\) internal
predecessors of \(y\) inside \(K_S\), and \(\rho_y(i)\) is the sum of the
\(i\) smallest terms of the list of values \(h(u)\), for \(u\) an internal
predecessor of \(y\) outside \(K_S\), padded with ones; this is well
defined because \(h\) has finitely many values. Hence the iteration on
\(K_S\) is determined by the following finite data: the internal arrows
inside \(K_S\), the set \(S\), the restriction \(h|_{K_S}\), and the numbers
\(\rho_y(i)\) for \(y\in K_S\), \(i\le n+1\). The size of \(K_S\) is bounded
in terms of \(s\) and \(L\), and all these numbers lie in a fixed finite
set. Therefore only finitely many such data occur up to isomorphism, and
since \(g_S\) is determined by them, all \(g_S\) with \(|S|\le s\) take
values in a fixed finite set. Each \(h_t\) is a Borel function of
\((S,y)\), because the internal predecessors of a point can be
enumerated in a Borel way (Lemma~\ref{lem:components}); hence so is the
limit.
\end{proof}

\subsection{Blocks and their tables}\label{sec:block}
\begin{definition}[Blocks]\label{def:block}
The \emph{block} of a seed \(S\) is the set
\[
  W_S=\{y:\ h(y)>0,\ g_S(y)=0\}\ \supseteq\ S
\]
of fresh points at which \(g_S\) vanishes.
\end{definition}

These are the points that have to be installed together with \(S\); for
instance, a fresh point with \(n\) installed internal predecessors and one
more in \(S\) belongs to \(W_S\). The block has the following
combinatorial description.

\begin{lemma}\label{lem:block}
\(W_S\) is the largest finite set \(T\supseteq S\) of fresh points such
that every \(y\in T\setminus S\) has at least \(n+1\) internal
predecessors in \(B\cup T\). In particular, \(W_S\) depends only on \(B\)
and \(S\), it lies in the component of \(S\), and it has at most \(L\)
points.
\end{lemma}

\begin{proof}
Let \(\varepsilon\) be the least positive value of \(g_S\), or \(1\) if
there is none; it exists since \(g_S=h\) off a finite set. Suppose that
some \(y\in W_S\setminus S\) had at most \(n\) internal predecessors in
\(B\cup W_S=\{g_S=0\}\). Then every choice in \eqref{eq:Sigma} at \(y\)
contains a padding \(1\) or a predecessor \(u\) with
\(h_t(u)\ge g_S(u)\ge\varepsilon\), so \(\Sigma_{h_t}(y)\ge\varepsilon\)
and, by induction on \(t\), \(h_t(y)\ge\min(h(y),a'\varepsilon)>0\). Thus
\(g_S(y)>0\), a contradiction. Conversely, let \(T\supseteq S\) be a
finite set of fresh points in which every \(y\in T\setminus S\) has
\(n+1\) internal predecessors in \(B\cup T\). Since
\(B\cup S\subseteq\{g_S=0\}\), Lemma~\ref{lem:wave}(1) allows us to apply
Lemma~\ref{lem:wcount} to \(g_S\), the constant \(a'\), the set
\(T\setminus S\) and \(k\equiv0\); it gives \(g_S=0\) on \(T\), so
\(T\subseteq W_S\). The last assertions follow from
Lemma~\ref{lem:wave}(2).
\end{proof}

\begin{definition}[Legal tables for blocks]\label{def:legaltable}
The \emph{inputs} of a block \(W=W_S\) are the points of
\[
  D(W)=\{z:\ u\to z\text{ is external for some } u\in W\}\ \cup\
  \bigcup_{u\in W}\ \bigcup_{v\in J_u} D_v ,
\]
which lie in components below that of \(S\). A \emph{legal table} for
\(W\) is a map \(\Phi\colon[q]^{D(W)}\to[q]^W\) such that, for every
\(\xi\in[q]^{D(W)}\), the map \(\Phi(\xi)\) respects every arrow inside
\(W\), the map \(\Phi(\xi)\cup\xi\) respects every external arrow
\(u\to z\) with \(u\in W\), and \(\Phi(\xi)\) respects every arrow between
a point \(u\in W\) and a point \(v\in J_u\), in either direction, when
\(v\) is given the colour \(f_v(\xi|_{D_v})\).
\end{definition}

\begin{lemma}\label{lem:legal}
Every block has a legal table. For each \(s\), the legal tables of the
blocks of seeds of size at most \(s\) have bounded size, and there is a
Borel enumeration \(\Phi_{S,1},\dots,\Phi_{S,I_S}\) of the legal tables of
\(W_S\).
\end{lemma}

\begin{proof}
Let \(C\) be the component of \(S\) and \(\xi\in[q]^{D(W_S)}\). Extend \(\xi\)
arbitrarily to \(\eta\colon X\setminus C\to[q]\), take \(\psi\) from
Lemma~\ref{lem:sol}(1), and let \(\Phi(\xi)=\psi|_{W_S}\). Since
\(D_v\subseteq D(W_S)\) for \(v\in J_u\), \(u\in W_S\), the value of \(\psi\)
at such \(v\) is \(f_v(\xi|_{D_v})\), and the requirements hold. The
sizes are bounded because \(|W_S|\le L\) and the sizes of the sets
\(D_v\) and \(J_u\) are bounded. Since finite sets are listed in the
fixed Borel order, a table is a finite string, and legality is a Borel
condition on \((S,\Phi)\), as \(\mu\) and the tables are Borel.
\end{proof}

\subsection{Many seeds at once}\label{sec:many}
Fix \(s\ge1\) and let \(L\) be as in Lemma~\ref{lem:wave}.

\begin{definition}[Patches]
The \emph{patch} of a seed \(S\) with \(|S|\le s\) is its internal forward
ball \(\Pi_S\) of radius \(L+1\).
\end{definition}

Thus
\[
  \Pi_S\ \supseteq\ \{g_S\ne h\}\ \supseteq\ W_S .
\]
The patch contains every point that drops and every internal successor
of such a point; this is why the radius is \(L+1\). Only \(W_S\) receives
tables; the rest of the patch is a buffer. The patch depends on \(s\)
through \(L\). All seeds handled by one move have size at most the same
\(s\), so their patches are computed with the same radius. In Step~2 of
the proof of Proposition~\ref{prop:force}, the sets \(\Pi_j\) are computed
at \(\sigma\), each with its own \(s=|S_j|\); they serve as finite sets that
later moves must avoid, and in the comparison of later histories with
\(\sigma\).

\begin{definition}[Installation]
Let \(\mathcal A\) be a family of seeds of size at most \(s\) with
pairwise disjoint patches, and for each \(S\in\mathcal A\) let \(\Phi_S\) be
a legal table for \(W_S\). The \emph{installation} of \(\mathcal A\) has
installed set and weight
\[
  B'=B\cup\bigcup_{S\in\mathcal A}W_S,\qquad
  h'=\begin{cases} g_S & \text{on } \Pi_S,\ S\in\mathcal A,\\
  h & \text{outside all patches,}\end{cases}
\]
and for \(u\in W_S\) the new table has \(D_u=D(W_S)\) and
\(f_u(\xi)=\Phi_S(\xi)(u)\). The tables at the points of \(B\) are kept
unchanged.
\end{definition}

Thus a move never changes or removes a table.

\begin{lemma}\label{lem:superpose}
The data of the installation of \(\mathcal A\) satisfy (T) and (W) with
\(m+1\) in place of \(m\), except possibly for Borel measurability, which
is established in Proposition~\ref{prop:menu}.
\end{lemma}

\begin{proof}
\emph{Weights.} Let \(y\in X\). Suppose first that some internal
predecessor of \(y\) drops under some \(S\in\mathcal A\). Then
\(y\in\Pi_S\), and no internal predecessor of \(y\) drops under another
\(S'\in\mathcal A\), as otherwise \(y\in\Pi_{S'}\). We claim that
\(h'(u)=g_S(u)\) for every internal predecessor \(u\) of \(y\). If
\(u\in\Pi_S\) this is the definition. If \(u\) lies in no patch, then \(u\)
does not drop under \(S\), so \(h'(u)=h(u)=g_S(u)\). If \(u\in\Pi_{S'}\) with
\(S'\ne S\), then \(u\) does not drop under \(S'\), since \(y\) would then
be in \(\Pi_{S'}\), nor under \(S\), since \(u\notin\Pi_S\); so
\(h'(u)=g_{S'}(u)=h(u)=g_S(u)\). Hence \(h'(y)=g_S(y)\) and
\(\Sigma_{h'}(y)=\Sigma_{g_S}(y)\), and \eqref{eq:W} with \(a'\) follows
from Lemma~\ref{lem:wave}(1). Otherwise no internal predecessor of \(y\)
drops, so \(\Sigma_{h'}(y)=\Sigma_h(y)\), and
\(h'(y)\le h(y)\le a\,\Sigma_h(y)\le a'\,\Sigma_{h'}(y)\). The new weight
vanishes exactly on \(B'\), and it has finitely many values by
Lemma~\ref{lem:wave}(3).

\emph{Tables.} The new inputs \(D(W_S)\) lie below the component of
\(S\), and their number is bounded. A point acquires new installed
internal predecessors from at most one block, since the internal
successors of points of \(W_S\) lie in \(\Pi_S\); so the bound on installed
internal predecessors increases by at most \(L\). For legality, let \(C\)
be a component and \(\eta\colon X\setminus C\to[q]\). The old tables in
\(C\) are consistent with each other and with \(\eta\) by legality. Each
new block in \(C\) is consistent with itself, with \(\eta\) and with the
old tables at the points of \(J_u\), \(u\in W_S\), by the definition of a
legal table; every old installed internal neighbour of a point
\(u\in W_S\) belongs to \(J_u\). Two different new blocks in \(C\) are
not joined by any arrow, because an internal arrow leaving \(W_S\) ends
in \(\Pi_S\). No other arrows need to be checked.
\end{proof}

\subsection{The kernel after an installation}\label{sec:kernelafter}
We keep the old matrix \(M\), including entries that are no longer
needed, and add a matrix \(N=\sum_{S\in\mathcal A}N_S\). For a seed \(S\) in
a component \(C\), the matrix \(N_S\) has the following nonzero rows.
\begin{enumerate}
\item[(a)] At \(v\in W_S\): the row \(b^{-1}\sum_{z\in D(W_S)}e_z\).
\item[(b)] At a point \(u\in\Pi_S\setminus W_S\) that is fresh at \(\sigma\)
(equivalently, after the installation, since \(W_{S'}\subseteq\Pi_{S'}\)
misses \(\Pi_S\) for \(S'\ne S\)): the row
\[
  \frac b{g_S(u)}\Big(\sum_{u\to y\ \mathrm{ext}}e_y+b^{-1}\sum_{v}\
  \sum_{z\in D_v}e_z\Big),
\]
where \(v\) runs over \(J_u\) and over the internal neighbours of \(u\) in
\(W_S\), and \(D_v=D(W_S)\) for the latter.
\item[(c)] At a fresh \(u\notin\Pi_S\) with an internal arrow into \(W_S\):
the row \(\frac1{h(u)}\sum_w\sum_{z\in D(W_S)}e_z\), the sum over the
\(w\in W_S\) with \(u\to w\).
\end{enumerate}
There may be infinitely many rows of type (c), but all their nonzero
entries lie in the columns \(D(W_S)\). Let \(Q_S\) be the set of columns of
the nonzero entries of \(N_S\). It is finite, of bounded size, and lies
below \(C\); every step of \(N\) leads to a strictly lower component. The
set \(Q_S\) depends only on \(\sigma\) and \(S\), not on \(\mathcal A\) or on
the chosen tables.

\begin{lemma}\label{lem:rows}
The matrix \(M+N\) satisfies (K1)--(K4) for the installation of
\(\mathcal A\), except possibly for Borel measurability, and
\(\|N\|_\infty\le\Theta\) for a constant \(\Theta\) depending only on
\(\sigma\) and \(s\).
\end{lemma}

\begin{proof}
(K2) and (K3) hold for \(M\), and every step of \(N\) leads to a lower
component. For (K4), new installed points are covered by the rows (a),
and old installed points by \(M\), since their tables did not change. Let
\(u\) be fresh after the installation. The internal part of
\eqref{eq:fresh} does not involve \(h\), and it is provided by \(M\) by
(K3). For the rest we distinguish cases.
\begin{itemize}
\item \(u\in\Pi_S\) for some \(S\in\mathcal A\). Then \(h'(u)=g_S(u)\), and the
row (b) of \(N_S\) covers the external arrows at \(u\), the old set
\(J_u\), and the new installed neighbours of \(u\) in \(W_S\). Let \(w\) be a
new installed internal neighbour of \(u\) in some \(W_{S'}\) with \(S'\ne S\).
Then \(w\to u\) is impossible, since \(u\) would lie in \(\Pi_{S'}\), so
\(u\to w\). The point \(u\) did not drop under \(S\), since otherwise \(w\)
would lie in \(\Pi_S\); hence \(h'(u)=h(u)\), and the row (c) of \(N_{S'}\)
provides the required term
\(\frac b{h'(u)}\,b^{-1}\sum_{z\in D(W_{S'})}e_z\).
\item \(u\) lies in no patch. Then \(u\) did not drop, and its old terms
are in \(M\). A new installed internal neighbour \(w\in W_{S'}\) of \(u\) is
a successor of \(u\), as before, and is covered by the row (c) of
\(N_{S'}\).
\end{itemize}
Since all entries are nonnegative, the contributions add up.

A row of \(N\) receives contributions from at most \(n+1\) seeds of
\(\mathcal A\): the one whose patch contains the point, and at most one
for each of its successors. The coefficients in (a) equal \(b^{-1}\); in
(b) they are at most \(b/\varepsilon_s\) on external successors and
\(1/\varepsilon_s\) on inputs, where \(\varepsilon_s\) is the least positive
value of the functions \(g_S\) with \(|S|\le s\) (Lemma~\ref{lem:wave}(3)), or \(1\) if there is no such value;
in (c) they are at most \(1/\delta\), since \(h(u)\ge\delta\). A column may
receive several such coefficients in the same row, but the number of
terms in a row is bounded in terms of \(n\), \(L\) and the bounds in (T).
This gives \(\Theta\) and (K1).
\end{proof}

The decay (K5) requires more care, since a path could alternate between
steps of \(N\), which we call \emph{new jumps}, and short stretches of
steps of \(M\). We prevent this by spacing the new jumps far apart in
\(M\). Choose \(r<r'<1\) and an integer \(k\ge1\) with
\begin{equation}\label{eq:k}
  \frac\Theta{r'}\sum_{j\ge k}A\Big(\frac r{r'}\Big)^j<1 .
\end{equation}

\begin{definition}[Spacing]
The family \(\mathcal A\) is \emph{spaced} if for all \(S,S'\in\mathcal A\)
no point of \(\Pi_{S'}\) can be reached from \(Q_S\) by \(j\) steps of \(M\),
for any \(0\le j\le k+1\).
\end{definition}

For \(S'=S\) this is automatic, since \(Q_S\) lies below the component of
\(S\) and steps of \(M\) never lead upwards.

\begin{lemma}\label{lem:decay}
If \(\mathcal A\) is spaced, then \(\|(M+N)^\ell\|_\infty\le A'(r')^\ell\)
for all \(\ell\ge0\), where \(A'\) depends only on \(A,r,r',\Theta,k\).
\end{lemma}

\begin{proof}
First, \(NM^jN=0\) for \(0\le j<k\). Otherwise there would be a new jump
into some \(z\in Q_S\), followed by \(j\) steps of \(M\) to a point \(z'\) whose
row in some \(N_{S'}\) is nonzero. Such a \(z'\) lies in \(\Pi_{S'}\) or has
an internal arrow into \(W_{S'}\subseteq\Pi_{S'}\), which is a step of \(M\) by
(K3). Thus \(\Pi_{S'}\) would be reached from \(Q_S\) in at most \(j+1\le k\)
steps, contradicting spacing.

Now expand \((M+N)^\ell/(r')^\ell\) as a sum of words in \(M/r'\) and
\(N/r'\), and put \(\Gamma=\sum_{j\ge0}A(r/r')^j\),
\(\Gamma_k=\sum_{j\ge k}A(r/r')^j\) and \(\kappa=\Theta/r'\). The words
without \(N\) contribute at most \(\Gamma\) in total over all \(\ell\). A
nonzero word containing \(t\ge1\) letters \(N\) has the form
\(M^{j_0}NM^{j_1}N\cdots NM^{j_t}\) with \(j_1,\dots,j_{t-1}\ge k\), and
distinct words correspond to distinct tuples \((j_0,\dots,j_t)\). By
submultiplicativity, the words with \(t\) letters \(N\) contribute, over all
\(\ell\), at most \(\Gamma^2\kappa(\kappa\Gamma_k)^{t-1}\). By \eqref{eq:k},
\(\kappa\Gamma_k<1\), and
\[
  \sum_{\ell\ge0}\frac{\|(M+N)^\ell\|_\infty}{(r')^\ell}\ \le\
  \Gamma+\frac{\Gamma^2\kappa}{1-\kappa\Gamma_k}=:A' .
\]
In particular, each term of the sum is at most \(A'\).
\end{proof}

\subsection{The countable menu}\label{sec:menu}

\begin{proposition}\label{prop:menu}
At every history \(\sigma\) whose data satisfy (T), (W) and (K), there is
a countable set of \emph{moves}, each of which produces a history of
length \(m+1\) whose data satisfy (T), (W) and (K), with the following
property. For every seed \(S_0\), every legal table \(\Phi\) for
\(W_{S_0}\), and every finite set \(F\subseteq X\), some move installs
\(W_{S_0}\) with the table \(\Phi\), and installs no other block whose
patch meets \(F\).
\end{proposition}

\begin{proof}
Fix witnesses \(A,r\) for (K5), a coding of finite sets of words and the
enumerations of Lemma~\ref{lem:legal} for this history. For each
\(s\ge1\), fix \(L,\Theta,r'\) and \(k\) as above. Fix one such \(s\).
We first attach to
each point \(p\) and each seed \(S\) with \(p\in\Pi_S\) a natural number
\(\nu_p(S)\), injective in \(S\) for fixed \(p\). Such an \(S\) lies in the
component of \(p\), so each of its points has the form \(\suc_w(p)\) for
some word \(w\) (Lemma~\ref{lem:components}). Fix a coding of finite sets
of words by natural numbers, and let \(\nu_p(S)\) be the least code of a
finite set \(\Omega\) of words such that \(\suc_w(p)\) is defined for
\(w\in\Omega\) and \(S=\{\suc_w(p):w\in\Omega\}\). This is Borel and
injective in \(S\).

A move consists of \(s\), a length \(\ell\in\N\), a labelling
\(\lambda\colon2^\ell\to\N\cup\{\mathrm{reject}\}\) and an index \(i\in\N_{\ge1}\).
A seed \(S\) with \(|S|\le s\) is \emph{accepted} if
\begin{itemize}
\item \(\lambda(\pi(p)|\ell)=\nu_p(S)\) for every \(p\in\Pi_S\), and
\item \(\lambda(\pi(z)|\ell)=\mathrm{reject}\) for every \(z\) reachable from
\(Q_S\) by \(j\) steps of \(M\), for some \(0\le j\le k+1\).
\end{itemize}
Each accepted block receives its \(i\)-th legal table in the enumeration
of Lemma~\ref{lem:legal} (the first one if there are fewer than \(i\)),
and the move is the installation of the family of accepted seeds,
together with the matrix \(M+N\).

If two accepted seeds \(S,S'\) had a common patch point \(p\), the label of
\(\pi(p)|\ell\) would be \(\nu_p(S)=\nu_p(S')\), so \(S=S'\). A point of an
accepted patch carries a number, not \(\mathrm{reject}\), so it is not
reachable from \(Q_{S'}\) in at most \(k+1\) steps of \(M\), for any accepted
\(S'\). Hence the accepted family has pairwise disjoint patches and is
spaced, and Lemmas~\ref{lem:superpose}, \ref{lem:rows}
and~\ref{lem:decay} give (T), (W) and (K), up to Borel measurability.

\emph{Measurability.} Acceptance of \(S\) is a Borel condition on \(S\): it
involves the finite set \(\Pi_S\) and the finitely many points reachable
from \(Q_S\) in at most \(k+1\) steps of the Borel matrix \(M\). Every seed
\(S\) relevant to a point \(y\), that is, with \(y\in\Pi_S\) or with an
internal arrow from \(y\) into \(W_S\), lies in the component of \(y\), and
the seeds contained in that component can be enumerated in a Borel way
from \(y\), by finite sets of words. The new installed set, the new
weight, the new tables and the rows of \(N\) at \(y\) are therefore
obtained from \(y\) by a countable Borel search, and are Borel.

Finally, let \(S_0\), \(\Phi\) and \(F\) be given; put \(s=|S_0|\) and let
\(C\) be the component of \(S_0\). The patch \(\Pi_{S_0}\) lies in \(C\), while
every point reachable from \(Q_{S_0}\) by steps of \(M\) lies in a
component below \(C\); so \(\Pi_{S_0}\) is disjoint from the finite set of
points reachable from \(Q_{S_0}\) in at most \(k+1\) steps of \(M\). Choose
\(\ell\) so large that \(\pi(\cdot)|\ell\) is injective on the union of these
two finite sets with \(F\). Label
\(\pi(p)|\ell\) by \(\nu_p(S_0)\) for \(p\in\Pi_{S_0}\), label every other
string \(\mathrm{reject}\), and let \(i\) be the index of \(\Phi\). Then
\(S_0\) is accepted and receives \(\Phi\). If another accepted seed \(S\) had
a patch point \(p\in F\), the label of \(\pi(p)|\ell\) would be a number, so
\(p\in\Pi_{S_0}\) and \(\nu_p(S)=\nu_p(S_0)\), which is impossible.

The menu at \(\sigma\) consists of all these moves, for all \(s\ge1\); it
is countable because the parameters range over a countable set.
\end{proof}

\begin{remark}
The two acceptance conditions are of a different nature. Membership in a
patch requires a label specific to the seed, because patches must be
disjoint. A point may be reachable from \(Q_S\) for uncountably many
seeds \(S\), but this is harmless, since all of them ask for the same
label, \(\mathrm{reject}\).
\end{remark}
%======================================================================
\section{Realizing a certificate}\label{sec:force}
%======================================================================

We return to a history \(\sigma\) of length \(m\), whose data satisfy (T),
(W) and (K), and to a point \(x\), with \(U\), \(V\), the requests and
\(R=R_\sigma(x)\) as in Section~\ref{sec:requests}. Throughout this section,
\(B\), \(h\), \(J_u\) and \(D_v\) refer to \(\sigma\), even when later
histories are considered.

\begin{proposition}\label{prop:force}
For every certificate \(c\) for \((\sigma,x)\) there is a history \(\tau\)
extending \(\sigma\) by finitely many moves of the menus of
Proposition~\ref{prop:menu} such that every element of \(\Sol_\tau\)
gives \(x\) the colour \(c(x)\).
\end{proposition}

The proof has three steps. In Step~1 we choose, in each component that
meets \(U\) or contains a fresh point at which a request is located, a
seed and a legal table for its block that, whenever its inputs are
compatible with \(c\), agrees with \(c\) on \(U\) and satisfies the soft
requests located in the block. In Step~2 these blocks are installed one
move at a time, each move leaving untouched the patches of the blocks
still to be installed. In Step~3 the requests are verified component by
component, from the bottom up.

\begin{proof}
\emph{Step 1: one table per component.} We interpret the requests via
\(c\): a hard request at \(y\) asks for the colour \(c(y)\), and a soft
request along \(u\to y\) asks to avoid \(\mu_{uy}(c(u))\). This makes sense
because the points with hard requests and the tails of soft requests lie
in \(R\). For each component \(C\) let \(S_C\) consist of the points of
\(U\cap C\) and the fresh points of \(C\) at which soft requests are
located. If \(S_C\) is nonempty, we call \(C\) \emph{active}; then \(S_C\) is
a seed, and we let \(W_C\) be its block at \(\sigma\). We define a table
\(\Phi_C\) for \(W_C\) separately at each \(\xi\in[q]^{D(W_C)}\), according
to the answers to two questions:
\begin{enumerate}
\item[(Q1)] is \(\xi(y)\ne\mu_{uy}(c(u))\) for every external arrow \(u\to y\)
with \(u\in U\cap C\)?
\item[(Q2)] is \(f_v(\xi|_{D_v})=c(v)\) for every \(v\in J_u\) with
\(u\in U\cap C\)?
\end{enumerate}
Both questions can be answered from \(\xi\), since \(D(W_C)\) contains the
external successors of \(U\cap C\) and the sets \(D_v\) for \(v\in J_u\),
\(u\in U\cap C\). If either answer is negative, let \(\Phi_C(\xi)\) be
the value at \(\xi\) of a fixed legal table for \(W_C\). If both answers are
positive, we let \(\Phi_C(\xi)\) be a colouring of \(W_C\) that satisfies the
requirements of a legal table at \(\xi\), equals \(c\) on \(U\cap C\), and
avoids \(\mu_{uy}(c(u))\) at the location of every soft request \(u\to y\)
with \(y\) fresh in \(C\); these locations lie in \(S_C\subseteq W_C\), which
is why \(S_C\) contains them. The resulting map \(\Phi_C\) is a legal table.

We show that such a colouring exists. Extend \(\xi\) arbitrarily to
\(\eta\colon X\setminus C\to[q]\), give each \(v\in B\cap C\) the value
\(f_v(\eta|_{D_v})\), and put \(c\) on \(U\cap C\). These values respect all
arrows with tail in \(C\) between points that have been assigned values:
\begin{itemize}
\item between installed points, and from installed points to
\(X\setminus C\), by legality;
\item inside \(U\cap C\), because \(c\) is a certificate;
\item between \(u\in U\cap C\) and an installed point \(v\) of \(C\), in either
direction: then \(v\in J_u\), its value is
\(f_v(\eta|_{D_v})=f_v(\xi|_{D_v})\), as \(D_v\subseteq D(W_C)\), which
equals \(c(v)\) by (Q2), and \(c\) respects the arrow because both ends
lie in \(R\);
\item from \(u\in U\cap C\) to \(X\setminus C\), by (Q1).
\end{itemize}
Moreover, the soft requests located in \(U\) are satisfied, since their
tails lie in \(U\subseteq R\) and \(c\) respects all arrows inside \(R\). Now
apply Lemma~\ref{lem:count} with \(Y\) the set of fresh points of \(C\) not
in \(U\), \(Z=X\setminus Y\), \(\varphi\) the values just assigned on
\(Z\), \(\vec H\) the set of arrows with tail in \(C\) and at least one end
in \(Y\), and
\[
  E(y)=\{\mu_{uy}(c(u)):\ u\to y\text{ is a soft request}\},
\]
so that \(|E(y)|\le t(y)\). An arrow of \(\vec H\) with head \(y\in Y\) has
its tail in \(C\), so it is internal. If no colouring of \(Y\) with the
required properties existed, we would get a finite nonempty set
\(T\subseteq Y\) of fresh points outside \(U\) with
\[
  t(y)+\#\{u\in B\cup U\cup T:\ u\to y\text{ internal}\}\ \ge\ n+1
  \qquad(y\in T).
\]
Then \(U\cup T\) would be admissible and strictly larger than \(U\),
contradicting the maximality of \(U\). Hence there is a colouring \(\psi\)
of \(C\), extending the assigned values on \(B\cap C\) and \(U\cap C\), such
that \(\eta\cup\psi\) respects all arrows with tail in \(C\) and \(\psi\)
avoids \(E(y)\) at each \(y\in Y\). Its restriction to \(W_C\) has the
required properties: for \(u\in W_C\) and \(v\in J_u\) we have
\(D_v\subseteq D(W_C)\), so the value of \(\psi\) at \(v\) is
\(f_v(\xi|_{D_v})\), and \(\eta=\xi\) on the heads of the external arrows
leaving \(W_C\).

No condition is imposed along external arrows \(z\to y\) entering \(C\).
If \(z\) is installed at some stage, its table respects the arrow by
legality, whatever the colour of \(y\) is; if \(z\) stays fresh, every
element of \(\Sol_\tau\) respects the arrow by definition, and \(\Sol_\tau\)
is nonempty by Lemma~\ref{lem:sol}(2).

\emph{Step 2: installing the blocks.} Let \(C_1,\dots,C_{k_1}\) be the active
components, write \(S_j=S_{C_j}\), and let \(\Pi_j\) be the patch of \(S_j\)
computed at \(\sigma\) with \(s=|S_j|\). We define histories
\(\sigma=\sigma_0\subseteq\sigma_1\subseteq\dots\subseteq\sigma_{k_1}=\tau\),
where \(\sigma_j\) extends \(\sigma_{j-1}\) by a move of
Proposition~\ref{prop:menu} that installs the block of \(S_j\) with the
table \(\Phi_{C_j}\) and installs no other block whose patch meets
\(F_j=\Pi_{j+1}\cup\dots\cup\Pi_{k_1}\). By Proposition~\ref{prop:menu}
applied at \(\sigma_{j-1}\), such a move exists once we know the
following.

\emph{Claim.} At \(\sigma_{j-1}\), the set \(S_j\) is a seed whose block is
\(W_{C_j}\), with the same set of inputs and the same legal tables as at
\(\sigma\).

A patch is an internal forward ball, whatever its radius, so it lies in
a single component. The installed set, the weights and the tables of
\(\sigma_{j-1}\) differ from those of \(\sigma\) only inside the patches,
computed at the history where each move was made, of the blocks
installed at the first \(j-1\) moves; the matrix may also have changed
elsewhere, through rows of type (c), but it plays no role here. These
patches avoid \(\Pi_j\): the patches of the blocks of
\(S_1,\dots,S_{j-1}\) lie in the components \(C_1,\dots,C_{j-1}\), and the
other blocks installed at the \(i\)-th move have patches that avoid
\(F_i\supseteq\Pi_j\). If
a point \(u\) changed its weight or its status at the \(i\)-th move, then
\(u\) dropped under the seed of the corresponding block, and by
Lemma~\ref{lem:wave}(2), applied at \(\sigma_{i-1}\), every internal
successor of \(u\) lies in the patch of that block, hence outside
\(\Pi_j\). Therefore the points of \(\Pi_j\) and their internal
predecessors kept their weights and their status. Since the internal
successors of points of \(W_{C_j}\) lie in \(\Pi_j\), the points of
\(W_{C_j}\) are still fresh and their sets \(J_u\) did not change; since
tables never change, neither did the sets \(D_v\), the set
\(D(W_{C_j})\), and the set of legal tables for \(W_{C_j}\).

Let \(W'\) be the block of \(S_j\) at \(\sigma_{j-1}\). By
Lemma~\ref{lem:block}, every point of \(W_{C_j}\setminus S_j\) has \(n+1\)
internal predecessors in \(B\cup W_{C_j}\), hence in
\(B_{\sigma_{j-1}}\cup W_{C_j}\), so \(W_{C_j}\subseteq W'\). Conversely, let
\(g^*\) be equal to \(g_{S_j}\), computed at \(\sigma\), on \(\Pi_j\), and to the
weight \(h_{\sigma_{j-1}}\) of \(\sigma_{j-1}\) elsewhere. By the previous
paragraph, \(h_{\sigma_{j-1}}=h=g_{S_j}\) on the internal predecessors of
points of \(\Pi_j\) that lie outside \(\Pi_j\), and
\(g_{S_j}=h=h_{\sigma_{j-1}}\) on the internal predecessors in \(\Pi_j\) of
points outside \(\Pi_j\). Hence \(\Sigma_{g^*}=\Sigma_{g_{S_j}}\) on \(\Pi_j\)
and \(\Sigma_{g^*}=\Sigma_{h_{\sigma_{j-1}}}\) outside \(\Pi_j\). Let \(m'\) be
the length of \(\sigma_{j-1}\) plus one, so that \(a_{m+1}\le a_{m'}\). By
Lemma~\ref{lem:wave}(1) on \(\Pi_j\), and by \eqref{eq:W} for
\(\sigma_{j-1}\) elsewhere, \(g^*(y)\le a_{m'}\Sigma_{g^*}(y)\) for every
\(y\). Moreover \(g^*\) vanishes on \(B_{\sigma_{j-1}}\cup S_j\), because no
point of \(\Pi_j\) was installed after \(\sigma\). By
Lemma~\ref{lem:wcount}, applied to \(g^*\) as in the proof of
Lemma~\ref{lem:block}, \(g^*=0\) on \(W'\). As \(g^*=h_{\sigma_{j-1}}>0\) at
fresh points outside \(\Pi_j\), we get \(W'\subseteq\Pi_j\), and then
\(W'\subseteq W_{C_j}\) by the definition of \(W_{C_j}\). This proves the
claim. The patch radius at \(\sigma_{j-1}\) may differ from the one at
\(\sigma\); this plays no role, since \(\Pi_j\) is only used for the
comparison with \(\sigma\), and the patch of \(S_j\) at \(\sigma_{j-1}\) lies
in \(C_j\).

\emph{Step 3: verification.} The moves made in Step~2 may also install
blocks other than those of \(S_1,\dots,S_{k_1}\). They only add tables, and
\(\Sol_\tau\subseteq\Sol_\sigma\) is nonempty by Lemma~\ref{lem:sol}(2). Let
\(c'\in\Sol_\tau\). List the finitely many components that meet \(R\) so
that each comes after those below it. By induction along this list we
show that \(c'\) satisfies all requests located in the component \(C\)
under consideration, and that \(c'=c\) on \(U\cap C\).
\begin{itemize}
\item Let \(v\in C\) be installed at \(\sigma\) with \(v\in V\) or \(v\in J_u\) for
some \(u\in U\). All points of \(D_v\) carry hard requests and lie below
\(C\), so by induction
\(c'(v)=f_v(c'|_{D_v})=f_v(c|_{D_v})=c(v)\), the last equality because
\(c\) is a certificate. This settles the hard requests at installed points
of \(C\), and also the soft requests along arrows \(u\to v\) with
installed location \(v\in C\), since then \(v\in V\) and
\(c'(v)=c(v)\ne\mu_{uv}(c(u))\).
\item Suppose that \(C\) is active and put \(\xi=c'|_{D(W_C)}\). Then (Q1)
holds by induction, since the external successors of points of \(U\cap C\)
carry soft requests and lie below \(C\), and (Q2) holds by the previous
item. As \(c'\) obeys the tables installed in \(W_C\), its restriction to
\(W_C\) is \(\Phi_C(\xi)\). Hence \(c'=c\) on \(U\cap C\), which contains every
fresh point of \(C\) with a hard request (Lemma~\ref{lem:largest}), and
\(c'\) satisfies the soft requests located at fresh points of \(C\).
\end{itemize}
A component that is not active contains no fresh point at which a
request is located, so the first item covers it. Since \(x\) carries a
hard request, \(c'(x)=c(x)\).
\end{proof}

%======================================================================
\section{Proofs of the main results}\label{sec:end}
%======================================================================

\begin{lemma}\label{lem:formula}
For every history \(\sigma\) obtained from the empty history by moves
of the menus of Proposition~\ref{prop:menu}, and every \(x\in X\),
\[
  P_\sigma(x)=\{c(x):\ c\text{ is a certificate for }(\sigma,x)\},
\]
and for each \(i\in[q]\) the set \(\{x\in X:i\in P_\sigma(x)\}\) is Borel.
\end{lemma}

\begin{proof}
By induction on its length, the data of \(\sigma\) satisfy (T), (W) and
(K): those of the empty history do, and every move preserves them by
Proposition~\ref{prop:menu}. Restricting elements of \(\Sol_\sigma\) to
\(R_\sigma(x)\) gives one inclusion. For the other, let \(c\) be a
certificate and take \(\tau\) from Proposition~\ref{prop:force}. Then
\(\Sol_\tau\) is nonempty by Lemma~\ref{lem:sol}(2), it is contained in
\(\Sol_\sigma\) because tables are never removed, and all its elements
give \(x\) the colour \(c(x)\).

\emph{Borel measurability.} The rounds of Definition~\ref{def:rounds}
use only points, arrows, the set \(B\) and the input sets \(D_v\), never
colours, weights or the matrix. At each round \(U\) lies in the finitely
many components that contain a request (Lemma~\ref{lem:largest}).
Starting from the locations of the requests, these components and their
finite subsets can be enumerated in a Borel way by finite sets of words
(Lemma~\ref{lem:components}), and admissibility of a finite set is a
Borel condition: it involves the internal predecessors of its points,
which can be enumerated inside the component, the set \(B\), and the
finitely many requests. Since \(U\) is the unique admissible set of
maximal size, it is a Borel function of the current requests, and so are
\(V\) and the requests of the next round. By Lemma~\ref{lem:stable} the
number of rounds needed is finite, and whether two consecutive rounds
agree is a Borel condition. Hence \(x\mapsto R_\sigma(x)\), together with
the arrows inside \(R_\sigma(x)\), the restrictions of \(\mu\) to them, and
the tables at its installed points, is Borel. Whether a map
\(R_\sigma(x)\to[q]\) is a certificate can be read off from these finite
data, and the claim follows. At no point are external predecessors
enumerated.
\end{proof}

\begin{proof}[Proof of Theorem~\ref{thm:general}]
At each history, the menu of Proposition~\ref{prop:menu} is countable
and nonempty (the move in which every label is \(\mathrm{reject}\)
installs nothing); fix a surjection from \(\N\) onto it. Then every
\(\sigma\in\N^{<\N}\) determines a history, obtained by applying the moves
named by its terms one after the other, and every history obtained by
moves of the menus arises in this way. Let \(\Sol_\sigma\) be the set of
\(\mu\)-colourings of \(X\) obeying all tables of the history determined by
\(\sigma\). These sets decrease along extensions, since tables are never
removed. Condition (1) of Proposition~\ref{prop:goal} holds by
Lemma~\ref{lem:sol}(2), and condition (2) by Lemma~\ref{lem:formula}. For
condition (3), let \(\sigma\in\N^{<\N}\) and \(x\in X\); the restriction to
\(R_\sigma(x)\) of an element \(c\) of \(\Sol_\sigma\) is a certificate, and
Proposition~\ref{prop:force} gives a history \(\tau\), determined by some
extension of \(\sigma\), with \(P_\tau(x)=\{c(x)\}\).
Proposition~\ref{prop:goal} now yields the theorem.
\end{proof}

\begin{proof}[Proof of Theorem~\ref{thm:main}]
Let \(\vec G\) consist of the pairs \((x,F_i(x))\) with \(F_i(x)\ne x\), except
that whenever both \((x,y)\) and \((y,x)\) would occur we keep only the one
with \(x<y\). This is a Borel orientation of \(G_F\) in which every point
has at most \(n\) successors. Apply Theorem~\ref{thm:general} with every
\(\mu_{xy}\) the identity, to the given Polish topology of \(X\).
\end{proof}

\begin{proof}[Proof of Corollary~\ref{cor:lists}]
Let \(\iota_i(x)\) be the \(i\)-th smallest element of \(\mathcal L(x)\),
for \(i\in[q]\). The maps \(\iota_i\) are Borel, since \(\iota_i(x)=k\) if
and only if \(k\in\mathcal L(x)\) and exactly \(i-1\) elements of
\(\mathcal L(x)\) are smaller than \(k\). For an arrow \(x\to y\) let
\(\mu_{xy}\) be the partial injection sending \(i\) to the unique \(j\) with
\(\iota_j(y)=\iota_i(x)\), if there is one. This is a Borel correspondence.
If \(c\) is given by Theorem~\ref{thm:general}, then
\(c'(x)=\iota_{c(x)}(x)\) has the required properties: it respects every
arrow, and \(c'^{-1}(k)=\bigcup_{i\in[q]}\{x:c(x)=i,\ \iota_i(x)=k\}\) has
the Baire property; moreover \(c'\) is Borel wherever \(c\) is.
\end{proof}
%======================================================================
\section*{Declaration on the use of artificial intelligence}
%======================================================================
The author has worked on Problem~5.14 of Kechris and Marks for several
years. Before obtaining the general result, he had developed a number
of ideas and partial results for the category case, including an
argument for functions with countable fibres.

The decisive idea that allowed the argument to be extended to arbitrary
fibres was found by the AI system GPT~6.3 Astra (OpenAI): to commit to
finite tables that are legal for every possible input, rather than to
individual colours. The proof presented here combines this idea with
the author's earlier work and with ideas from Bernshteyn, Hou, Shinko
and Weilacher~\cite{BHSW}.

Claude (Anthropic) also assisted with the exposition, the checking of
details and the literature search. The author has verified the proof
and takes full responsibility for the contents of this paper.

\begingroup\raggedright

\endgroup

\end{document}